\documentclass[12pt,a4paper]{amsart}

\usepackage{tikz}
\tikzset{
op/.style = {shape=rectangle, rounded corners, draw=black, align=center,
fill=blue!30},base align tikzpicture/.style={execute at end picture={
\path (current bounding box.north) -- (current bounding box.south)
node[midway](Xphantom){\phantom{X}};},baseline={(Xphantom.base)}}
        }
\usepackage{tikz-cd}

\usepackage{graphicx} 
\usepackage{hyperref}
\usepackage[notref,notcite]{}
\hypersetup{
    colorlinks=true,
    linkcolor=blue,
    filecolor=magenta,     
    urlcolor=cyan,
    pdftitle={Codimbraid},
    }
\usepackage{amssymb,amsmath,amsthm,amsfonts,mathrsfs,bbm}
\usepackage{array,amssymb,amsxtra} 
\usepackage{geometry}
\usepackage[shortlabels]{enumitem} 
\usepackage[normalem,normalbf]{ulem}
\usepackage[all]{xy} 
\usepackage[american]{babel}
\usepackage{fancybox}
\usepackage{diagbox}
\usepackage{thmtools}
\usepackage{cite}
\usepackage{yhmath}
\usepackage{stmaryrd}

\newcommand{\Z}{\mathbb{Z}} 

\newcommand{\B}{\mathcal{B}}

\newcommand{\Dist}{\mathrm{Dist}}
\usepackage{thmtools}

\DeclareMathOperator{\GL}{GL}

\newtheorem{theorem}{Theorem }[section]
\newcommand{\bt}{\begin{theorem}}
\newcommand{\et}{\end{theorem}}

\definecolor{navajowhite}         {rgb}{1.00,0.87,0.68}
\newtheorem{prop}[theorem]{Proposition}
\newcommand{\bp}{\begin{prop}}
\newcommand{\ep}{\end{prop}}

\newtheorem{dep}[theorem]{Proposition-Definition}
\newcommand{\bdep}{\begin{dep}}
\newcommand{\edep}{\end{dep}}

\newtheorem{cor}[theorem]{Corollary}
\newcommand{\bc}{\begin{cor}}
\newcommand{\ec}{\end{cor}}
\definecolor{babyblueeyes}{rgb}    {0.63, 0.79, 0.95}
\newtheorem{lemma}[theorem]{Lemma}
\newcommand{\bl}{\begin{lemma}}
\newcommand{\el}{\end{lemma}}

\theoremstyle{definition}

\newtheorem{dfn}[theorem]{Definition}
\newcommand{\bd}{\begin{dfn}}
\newcommand{\ed}{\end{dfn}}

\theoremstyle{remark}

\newtheorem{rmq}[theorem]{Remark}
\newcommand{\brq}{\begin{rmq}}
\newcommand{\erq}{\end{rmq}}

\theoremstyle{definition}

\newtheorem{ex}[theorem]{Example}
\newcommand{\bex}{\begin{ex}}
\newcommand{\eex}{\end{ex}}

\newcommand{\bpf}{\begin{proof}}
\newcommand{\epf}{\end{proof}}

\title[]{The universal cosovereign Hopf algebras of Kac type are distribution separated}
\author{Julien Bichon}
\address{Universit\'e Clermont Auvergne, CNRS, LMBP, F-63000 CLERMONT-FERRAND, FRANCE}
\email{julien.bichon@uca.fr}

\thanks{Work funded by ANR-25-CE40-5010}

\begin{document}

 \begin{abstract}
 	We show that  the universal cosovereign Hopf algebras of Kac type are distribution separated, in the sense that their augmentation ideal is residually nilpotent. This holds over any base field, and generalizes a previous result of Franz, Freslon and Skalski, who worked  over the field of complex numbers.
 \end{abstract}
 
 \maketitle
 
 \section{Introduction}
 
 Let $H$ be a Hopf algebra over a field $k$, with augmentation ideal denoted $I$. Inspired by the terminology used in the theory of algebraic groups \cite{jan}, we define the \textbf{distribution algebra of $H$} by
 \[\Dist(H) = \{f \in H^* \ \mid \ \ f_{|I^n}=0 \ \text{for some} \ n\geq 0\}\]
 This  algebra is denoted  $H'$ in \cite[Definition 9.2.3]{mon},
 and it is a classical fact \cite[Lemma 9.2.1]{mon} that $\Dist(H)$ is a Hopf subalgebra of $H^\circ$, the dual Hopf algebra of $H$. 
When $H=\mathcal O(G)$ is the coordinate Hopf algebra of a linear algebraic group $G$, $\Dist(G)$ is the familiar distribution algebra of $G$, which, when $k$ has characteristic zero, coincides with $U(\mathfrak{g})$, the enveloping algebra of the Lie algebra of $G$.

 We say that $H$ is \textbf{distribution separated} if $\Dist(H)$ separates the elements of $H$, in the sense that for any nonzero $x\in H$, there exists $f\in \Dist(H)$ such that $f(x)\not =0$. This is equivalent to requiring that the augmentation ideal $I$ is \textbf{residually nilpotent}, \textsl{i.e.} that \[\bigcap_{n\geq 1}I^n = \{0\}\]
 An interesting representation-theoretic feature of distribution separated and finitely generated Hopf algebras is that they are \textbf{residually finite-dimensional}, \textsl{i.e.} finite-dimensional representations of $H$ separate the elements of $H$: this follows from \cite[Lemma 9.2.3]{mon} (each ideal $I^n$ has finite codimension in $H$). 
 

Distribution separability is well understood in a number of classical commutative or cocommutative situations:

 \begin{enumerate}
   \item If $H=\mathcal O(G)$ with $G$ a linear algebraic group, then $\mathcal O(G)$ is distribution separated if and only if $G$ is connected, see e.g. \cite{abe}.
   \item If $H=k\Gamma$, with $\Gamma$ a discrete group: if $k$ has characteristic zero, then $H$ is distribution separated if and only if $\Gamma$ is residually torsion-free nilpotent; if $k$ has positive characteristic $p>0$ then $H$ is distribution separated precisely when $\Gamma$ is residually a nilpotent $p$-group of bounded exponent. See \cite{pass}.  
  \end{enumerate}

Apart from these classical situations, it seems that the concept of distribution separability has not been truly considered as a useful one in noncommutative and noncocommutative settings until it appeared in a context of noncommutative probability in the work of Franz, Freslon and Skalski \cite{ffs}, in relation with the concept of ``Gaussian compact quantum group''. In particular it is shown in \cite[Proposition 4.6]{ffs} that $\mathcal O(U_n^+)$, the coordinate algebra of Wang's free unitary quantum group \cite{wan95}, is distribution separated. 

The aim of this note is to generalize the above mentioned result of Franz-Freslon-Skalski to the case of an arbitrary field $k$.

For $n \geq 2$, recall that the universal cosovereign Hopf algebra of Kac type $H_n$ (this is $H(I_n)$ in \cite{bi01}) is the $k$-algebra presented by generators
 $(u_{ij})_{1 \leq i,j \leq n}$, 
 $(v_{ij})_{1 \leq i,j \leq n}$, submitted to the  relations:
 $$ {u} {v^t} = { v^t} u = I_n ; \quad {v} {u^t}  = 
 {u^t}v = I_n,$$
 where $u= (u_{ij})$, $v = (v_{ij})$ and $I_n$ is
 the identity $n \times n$ matrix. The algebras $H_n$ have a natural Hopf algebra structure given by 
\begin{gather*}
\Delta(u_{ij}) = \sum_l u_{il} \otimes u_{lj}, \quad
\Delta(v_{ij}) = \sum_l v_{il} \otimes v_{lj}, \\
\varepsilon (u_{ij}) = \varepsilon (v_{ij}) = \delta_{ij}, \quad 
S(u) = {v^t}, \quad S(v) = { u^t}.
\end{gather*}
 They are called the universal cosovereign Hopf algebras of Kac type (Kac type refers to the fact that the antipode satisfies $S^2={\rm id}$)  in view of  a universal property that makes them play, for Hopf algebras of Kac type, a role similar to that of the general linear groups in algebraic group theory, and to that of the free groups in discrete group theory. In particular, any finitely generated Hopf algebra of Kac type is a quotient of one $H_n$. See \cite{bi01,bic07} for more details. When $k=\mathbb C$, 
 we have $H_n= \mathcal O(U_n^+)$.  
 
 Our main result is as follows.

\begin{theorem}\label{thm:HnDS}
 The Hopf algebras $H_n$, $n\geq 2$, are distribution separated, and hence in particular are residually finite-dimensional.
\end{theorem}

The proof is done by finding a convenient basis of $H_n$, associated with generators of $H_n$ belonging to the augmentation ideal, and consisting of elements that are monomials in those generators.  The basis is obtained thanks to  the Diamond Lemma \cite{ber}, and is valid over any base field. We think that this proof should be of interest as well to people only working with $k=\mathbb C$ (as in \cite{ffs}), because the arguments are, in our opinion, simpler and more direct than those in \cite{ffs}, which relied on delicate topological generation results by Chirvasitu \cite{chi}.

There is a more general version of the universal cosovereign Hopf algebras, depending on arbitrary matrices $F\in  \GL_n(k)$ and allowing the non-Kac type case, but \cite[Proposition 4.11]{ffs} prevents non-Kac type Hopf algebras from being distribution separated (the obstruction holds over any field). See \cite{ob} for an overview of troubles created by the non-Kac type situation, mainly in the operator algebraic framework.

This work is organized as follows: Theorem \ref{thm:HnDS} is proved in Section \ref{sec:pf}, and is used in Section \ref{sec:appl} to show that a certain Hopf ideal of finite codimension in the universal orthogonal or symplectic Hopf algebras is residually nilpotent, and hence that these algebras are residually finite-dimensional.

\subsection*{Acknowledgments and use of AI} I had the idea of proving the distribution separation of $H_n$ working directly inside $H_n$ by using an appropriate set of generators belonging to the augmentation ideal after reading the preprint version of \cite{ffs} in 2022. At that moment I could not find time to explore whether the idea could work, and the idea stayed untouched until November 2026, when I had the opportunity to work with Claude Opus 5.5. Claude analysed the situation, proposed an adequate set of generators, checked the resolvability of all the ambiguities involved in the given presentation, and added a weight argument simplifying the validation of the initial idea, thus providing me with enough motivation to carry out the project, and I finally wrote the paper. 
 It is interesting to note that the computations by Claude to provide  the adequate basis of $H_n$ are not truly more involved than the ones I had performed long ago in my paper \cite{bic07} to find another basis, and hence my feeling is that the paper remains at a very human level. I am pleased to thank Arnaud Guillin for allowing me to have a seat in his workspace on Claude.

 \section{Proof of Theorem \ref{thm:HnDS}}\label{sec:pf}
 
 \subsection{A new presentation for $H_n$} Our first aim is to provide a new presentation of $H_n$, with the generators belonging to the augmentation ideal.

 \begin{prop}\label{prop:newpres} For $i,j\in\{1, \ldots, n\}$, put 
 $x_{ij} = u_{ij}-\delta_{ij}$ and   $z_{ij}=u_{ij}+v_{ji}-2\delta_{ij}$. 
 The relations 
  \begin{align*}
(\mathrm A_{ij})&\ \ \sum_{l=1}^n x_{il}x_{lj} = z_{ij}+\sum_{l=1}^n z_{il}x_{lj}, &
(\mathrm B_{ij})&\ \ \sum_{l=1}^n x_{lj}x_{il} = z_{ij}+\sum_{l=1}^n z_{lj}x_{il},\\
(\mathrm C_{ij})&\ \ \sum_{l=1}^n x_{il}z_{lj} = \sum_{l=1}^n z_{il}x_{lj}, &
(\mathrm D_{ij})&\ \ \sum_{l=1}^n x_{lj}z_{il} = \sum_{l=1}^n z_{lj}x_{il},
\end{align*}
define a presentation of $H_n$ by generators and relations. The augmentation ideal $I$ of $H_n$ is generated by the elements $x_{ij}$, $z_{ij}$, $1\leq i,j\leq n$, with moreover $z_{ij}\in I^2$ for any $i,j$.
 \end{prop}

 \begin{proof}
  Denote temporarily by $K_n$ the algebra presented by generators $x_{ij}$, $z_{ij}$, $1\leq i,j\leq n$ and  submitted to the above relations. It is an immediate verification that there is a unique algebra morphism $\phi : K_n \to H_n$ defined by 
  \[\phi(x_{ij})=u_{ij}-\delta_{ij}, \quad \phi(z_{ij}) = u_{ij}+v_{ji}-2\delta_{ij} \]
  The inverse algebra map $\phi^{-1} : H_n \to K_n$ is then defined by
  \[
   \phi^{-1}(u_{ij})=x_{ij} + \delta_{ij}, \ \phi^{-1}(v_{ij}) =-x_{ji}+z_{ji}+\delta_{ij}
  \]
The reader will easily check that $\phi$ and $\phi^{-1}$ are indeed inverse algebra maps, and hence the statement in the proposition follows immediately (that 
$z_{ij}\in I^2$ follows from  relations of type A or B). \end{proof}

 \subsection{An adequate basis for $H_n$}
 From now on we endow $H_n$ with the presentation provided by Proposition \ref{prop:newpres}. 
 Our aim  is to use the Diamond Lemma to obtain a basis of $H_n$, whose elements belong to $\{1\} \cup I$. 
 
 The relations A$_{ij}$, B$_{ij}$, C$_{ij}$, D$_{ij}$ provide us with the following reduction system $\Sigma$ in the free algebra $k\langle x_{ij}, z_{ij}\rangle$:

\begin{align*}
	\left\{
	\begin{aligned}
(\mathrm A_{ij})\quad & x_{i1}x_{1j} \ \longrightarrow \ -\sum_{l=2}^nx_{il}x_{lj}+z_{ij}+\sum_{l=1}^n z_{il}x_{lj}, & & 1\le i,j\le n,\\
(\mathrm C_{ij})\quad & x_{i1}z_{1j}\ \longrightarrow\ -\sum_{l=2}^nx_{il}z_{lj}+\sum_{l=1}^n z_{il}x_{lj}, & & 1\le i,j\le n,\\
(\mathrm B_{ij})\quad & x_{nj}x_{in}\ \longrightarrow\ -\sum_{l=1}^{n-1} x_{lj}x_{il}+z_{ij}+\sum_{l=1}^n z_{lj}x_{il}, & & 1\le i,j\le n,\\
(\mathrm D_{ij})\quad & x_{nj}z_{in}\ \longrightarrow\ -\sum_{l=1}^{n-1}x_{lj}z_{il}+\sum_{l=1}^n z_{lj}x_{il}, & & 1\leq i,j \le n.
\end{aligned}
\right.
\end{align*}

Put $X=\{x_{ij}, z_{ij}, \ 1\leq i,j\leq n\}$ and let $\mathcal W =\langle X\rangle$ be the monoid of words on $X$.
We endow $X$ with a total order as follows: every $z_{ij}$ is smaller than every $x_{ab}$,
the elements $z_{ij}$ are ordered arbitrarily, and
\[
x_{ab}<x_{cd}\iff a<c,\ \text{or}\ a=c\ \text{and}\ b>d .
\]
This means that inside a row, $x_{i1}$ is the largest element, and inside a column, $x_{nj}$ is the
largest element. We order words by length, and then lexicographically according to the order on $X$. We get a
semigroup order on $\mathcal W$ with the descending chain condition, and it is clear that the reduction system $\Sigma$ transforms  words into linear combinations of words that are smaller with respect to $<$. Hence we are in the situation where we can apply the Diamond Lemma \cite{ber} to obtain a basis of reduced words, provided that all the ambiguities are resolvable.

\begin{lemma}
There are two inclusion ambiguities: $(x_{n1}x_{1n},x_{n1}x_{1n})$ and $(x_{n1}z_{1n},x_{n1}z_{1n})$.   
	The overlap ambiguities are 
	\[( x_{i1}x_{11},  x_{11}x_{1j}), \quad ( x_{i1}x_{11},  x_{11}z_{1j}), \quad ( x_{nj}x_{nn},  x_{nn}x_{in}),  \quad ( x_{nj}x_{nn},  x_{nn}z_{in}), \quad 1\le i,j\le n.
 \]
 All these ambiguities are resolvable.
\end{lemma}
 
 \begin{proof} It is immediate to check that we indeed have listed all the ambiguities, and we have to check that they are resolvable.
 
  $\bullet$ We begin with the inclusion ambiguity  $(x_{n1}x_{1n},x_{n1}x_{1n})$. Reducing $x_{n1}x_{1n}$ first with $\mathrm{A}_{nn}$, and
  then reducing  with $\mathrm B_{qq}$ for each $q\ge 2$, gives
\begin{align*}
x_{n1}x_{1n}&\to-\sum_{q\ge2}x_{nq}x_{qn}+z_{nn}+\sum_q z_{nq}x_{qn}\\
&\to\sum_{q\ge2}\sum_{l<n}x_{lq}x_{ql}-\sum_{q\ge2}z_{qq}-\sum_{q\ge2}\sum_l z_{lq}x_{ql}+z_{nn}+\sum_q z_{nq}x_{qn}.
\end{align*}
Reducing $x_{n1}x_{1n}$ with $\mathrm B_{11}$, then reducing with $\mathrm A_{qq}$ for each $q<n$, gives
\begin{align*}
x_{n1}x_{1n}&\to-\sum_{q<n}x_{q1}x_{1q}+z_{11}+\sum_q z_{q1}x_{1q}\\
&\to\sum_{q<n}\sum_{l\ge2}x_{ql}x_{lq}-\sum_{q<n}z_{qq}-\sum_{q<n}\sum_l z_{ql}x_{lq}+z_{11}+\sum_q z_{q1}x_{1q}.
\end{align*}
Both results are equal to
\[
\sum_{a<n,\ b\ge2}x_{ab}x_{ba}\;-\sum_{1<a<n}z_{aa}\;-\sum_{a,b}z_{ab}x_{ba}\;+\sum_a z_{a1}x_{1a}\;+\sum_b z_{nb}x_{bn}.
\]

$\bullet$ For the inclusion ambiguity  $(x_{n1}z_{1n},x_{n1}z_{1n})$, similarly as before, reducing $x_{n1}z_{1n}$ with $\mathrm C_{nn}$ and then with each $\mathrm D_{ll}$, $l\geq 2$, or with
$\mathrm D_{11}$ and then with each  $\mathrm C_{ll}$, $l<n$, gives in both
cases
\[
\sum_{a<n,\ b\ge2}x_{ab}z_{ba}\;-\sum_{a,b}z_{ab}x_{ba}\;+\sum_a z_{a1}x_{1a}\;+\sum_b z_{nb}x_{bn}.
\]

$\bullet$ We now proceed with the overlap ambiguity $(x_{i1}x_{11},  x_{11}x_{1j})$. 
 Reducing $W=x_{i1}x_{11}x_{1j}$ with
$\mathrm A_{i1}$, then with $\mathrm{A}_{qj}$  for each $q\ge2$ on the first part of the sum gives:
\begin{align*}
W&\to-\sum_{q\ge2}x_{iq}x_{q1}x_{1j}+z_{i1}x_{1j}+\sum_q z_{iq}x_{q1}x_{1j}\\
&\to\sum_{q,l\ge2}x_{iq}x_{ql}x_{lj}-\sum_{q\ge2}x_{iq}z_{qj}-\sum_{q\ge2}\sum_l x_{iq}z_{ql}x_{lj}
+z_{i1}x_{1j}+\sum_q z_{iq}x_{q1}x_{1j}.
\end{align*}
Reducing $W=x_{i1}x_{11}x_{1j}$ with $\mathrm A_{1j}$, then with $\mathrm A_{il}$, $l\ge 2$ (on $x_{i1}x_{1l}$),  with $\mathrm C_{ij}$ (on $x_{i1}z_{1j}$)  and with $\mathrm C_{il}$ (on $x_{i1}z_{1l}$) gives 
\begin{align*}
W&\to-\sum_{l\ge2}x_{i1}x_{1l}x_{lj}+x_{i1}z_{1j}+\sum_l x_{i1}z_{1l}x_{lj}\\
&\to\sum_{q,l\ge2}x_{iq}x_{ql}x_{lj}-\sum_{l\ge2}z_{il}x_{lj}-\sum_{l\ge2}\sum_q z_{iq}x_{ql}x_{lj}
-\sum_{q\ge2}x_{iq}z_{qj}+\sum_q z_{iq}x_{qj}\\
&\qquad-\sum_l\sum_{q\ge2}x_{iq}z_{ql}x_{lj}+\sum_{l}\sum_q z_{iq}x_{ql}x_{lj}.
\end{align*}
In the last expression, $\sum_q z_{iq}x_{qj}-\sum_{l\ge2}z_{il}x_{lj}=z_{i1}x_{1j}$, and the
two sums of words $z_{iq}x_{ql}x_{lj}$ leave only the terms $l=1$, namely
$\sum_q z_{iq}x_{q1}x_{1j}$. The two results therefore coincide.

$\bullet$ We now proceed with $(x_{i1}x_{11},  x_{11}z_{1j})$.
 Reducing $W=x_{i1}x_{11}z_{1j}$ with
$\mathrm A_{i1}$ (on $x_{i1}x_{11}$), then with  $\mathrm C_{qj}$ (on $x_{q1}z_{1j}$) in both sums  (for $q\ge2$ in
the first one, for all $q$ in the last one), gives:
\begin{align*}
W&\to-\sum_{q\ge2}x_{iq}x_{q1}z_{1j}+z_{i1}z_{1j}+\sum_q z_{iq}x_{q1}z_{1j}\\
&\to\sum_{q,l\ge2}x_{iq}x_{ql}z_{lj}-\sum_{q\ge2}\sum_l x_{iq}z_{ql}x_{lj}+z_{i1}z_{1j}
-\sum_q\sum_{l\ge2}z_{iq}x_{ql}z_{lj}+\sum_{q,l}z_{iq}z_{ql}x_{lj}.
\end{align*}
Reducing  $W=x_{i1}x_{11}z_{1j}$ with  $\mathrm C_{1j}$ (on $x_{11}z_{1j}$),   then with $\mathrm A_{il}$ (on $x_{i1}x_{1l}$, $l\ge2$) and with $\mathrm C_{il}$ (on $x_{i1}z_{1l}$) gives
\begin{align*}
W&\to-\sum_{l\ge2}x_{i1}x_{1l}z_{lj}+\sum_l x_{i1}z_{1l}x_{lj}\\
&\to\sum_{q,l\ge2}x_{iq}x_{ql}z_{lj}-\sum_{l\ge2}z_{il}z_{lj}-\sum_{l\ge2}\sum_q z_{iq}x_{ql}z_{lj}
-\sum_l\sum_{q\ge2}x_{iq}z_{ql}x_{lj}+\sum_{q,l}z_{iq}x_{ql}x_{lj}.
\end{align*}
Finally we reduce, in the last sum, the words $z_{iq}x_{q1}x_{1j}$ (terms $l=1$) with
$\mathrm A_{qj}$. They become
$-\sum_q\sum_{l\ge2}z_{iq}x_{ql}x_{lj}+\sum_q z_{iq}z_{qj}+\sum_{q,l}z_{iq}z_{ql}x_{lj}$,
which cancels the terms $l\ge2$ of that sum. Since
$\sum_q z_{iq}z_{qj}-\sum_{l\ge2}z_{il}z_{lj}=z_{i1}z_{1j}$, we obtain the same expression as
above.

$\bullet$ The resolvability of the overlap ambiguities  $(x_{nj}x_{nn},  x_{nn}x_{in})$ and $( x_{nj}x_{nn},  x_{nn}z_{in})$ is similar to the previous ones, with the reductions A, C replaced by the reductions B, D and the index $n$ in place of $1$.

Explicitly, for
$W=x_{nj}x_{nn}x_{in}$: reducing with $\mathrm B_{nj}$, then reducing with $\mathrm B_{iq}$ (on each $x_{nq}x_{in}$ for $q<n$) gives
\begin{align*}
W&\to-\sum_{q<n}x_{qj}x_{nq}x_{in}+z_{nj}x_{in}+\sum_q z_{qj}x_{nq}x_{in}\\
&\to\sum_{q,l<n}x_{qj}x_{lq}x_{il}-\sum_{q<n}x_{qj}z_{iq}-\sum_{q<n}\sum_l x_{qj}z_{lq}x_{il}
+z_{nj}x_{in}+\sum_q z_{qj}x_{nq}x_{in}.
\end{align*}
Reducing with $\mathrm B_{in}$, then  with $\mathrm B_{lj}$ (on $x_{nj}x_{ln}$ for $l<n$), with $\mathrm D_{ij}$ (on
$x_{nj}z_{in}$)  and with $\mathrm D_{lj}$ (on $x_{nj}z_{ln}$) gives
\begin{align*}
W&\to-\sum_{l<n}x_{nj}x_{ln}x_{il}+x_{nj}z_{in}+\sum_l x_{nj}z_{ln}x_{il}\\
&\to\sum_{q,l<n}x_{qj}x_{lq}x_{il}-\sum_{l<n}z_{lj}x_{il}-\sum_{l<n}\sum_q z_{qj}x_{lq}x_{il}
-\sum_{q<n}x_{qj}z_{iq}+\sum_q z_{qj}x_{iq}\\
&\qquad-\sum_l\sum_{q<n}x_{qj}z_{lq}x_{il}+\sum_{l}\sum_q z_{qj}x_{lq}x_{il},
\end{align*}
which equals the previous expression, since
$\sum_q z_{qj}x_{iq}-\sum_{l<n}z_{lj}x_{il}=z_{nj}x_{in}$ and the sums of words
$z_{qj}x_{lq}x_{il}$ leave only the terms $l=n$.

To finish with $W=x_{nj}x_{nn}z_{in}$,  we obtain that both reductions finish at
\[
\sum_{q,l<n}x_{qj}x_{lq}z_{il}-\sum_{q<n}\sum_l x_{qj}z_{lq}x_{il}+z_{nj}z_{in}
-\sum_q\sum_{l<n}z_{qj}x_{lq}z_{il}+\sum_{q,l}z_{qj}z_{lq}x_{il}.
\]
On one side, we apply first $\mathrm B_{nj}$, then $\mathrm D_{iq}$ (on $x_{nq}z_{in}$ for $q<n$ after
$x_{qj}$, and for all $q$ after $z_{qj}$). On the other side, we apply $\mathrm D_{in}$,  then $\mathrm B_{lj}$ (on $x_{nj}x_{ln}$  for $l<n$), then $\mathrm{D}_{lj}$ (on $x_{nj}z_{ln}$) and finally $\mathrm B_{iq}$ (on $z_{qj}x_{nq}x_{in}$). 
 \end{proof}

 The Diamond Lemma \cite[Theorem 1.2]{ber} then ensures that the set of reduced words for the reduction system $\Sigma$ is a linear basis of $H_n$:

 \begin{prop}
 The set 
 \[\mathcal B =
  \left\{a_{i_1,j_1} \cdots a_{i_m,j_m} \,\middle|\,
  \begin{aligned}
  m\geq 0, \ 1\le i_1, \ldots , i_m, j_1, \ldots , j_m \le n, \ a_{i_l,j_l}\in\{x_{i_l,j_l}, z_{i_l,j_l}\} \\
a_{i_l,j_l}a_{i_{l+1},j_{l+1}} \not \in \{x_{i1}x_{1j}, x_{i1}z_{1j}, x_{nj}x_{in}, x_{nj}z_{in}, \ 1\le i,j\le n\}
\end{aligned}
  \right\} \]
 is a linear basis of $H_n$.
\end{prop}

\subsection{Weights on monomials}
Recall that $\mathcal W$ denotes the monoid of words on $X=\{x_{ij}, z_{ij}, \ 1\leq i,j\leq n\}$.  We define the weight map 
\[\mu : \mathcal W \longrightarrow \mathbb N\] as the unique monoid morphism such that $\mu(x_{ij})=1$ and $\mu(z_{ij})=2$ for any $i,j$.

\begin{lemma}
	Let $w \in \mathcal W$. If we perform a reduction on $w$, the resulting element of $k\mathcal W $ is a linear combination of words  $w'$ with $\mu(w')\geq \mu(w)$.
\end{lemma}

\begin{proof}
	Reductions of type A (resp. B) transform the weight $2$ elements $x_{i1}x_{1j}$ (resp. $x_{nj}x_{in}$) into a linear combination of words with weight $2$ or $3$, while reductions of type C (resp. D) transform the weight $3$ elements $x_{i1}z_{1j}$ (resp. $x_{nj}z_{in}$) into a linear combination of words with weight $3$. The result follows, since $\mu$ is a morphism of monoids.
\end{proof}

Our next result finishes the proof of  Theorem \ref{thm:HnDS}.

\begin{prop} For $m\geq 0$, put $F_m =\mathrm{Span}\left( w \in \mathcal B \mid \mu(w)\geq m\right)\subset H_n$. We have $I^m=F_m$, and hence  $\bigcap_{m\geq 1}I^m = \{0\}$.
	\end{prop}
	
	\begin{proof}
		It follows from the previous lemma that for $w_1,w_2\in \mathcal B$, the element $w_1w_2$ in $H_n$ is a linear combination of words of $\mathcal B$ having weight greater than or equal  to $\mu(w_1w_2) =\mu(w_1)+\mu(w_2)$. Hence, for $a,b\geq 0$,  we have $F_aF_b\subset F_{a+b}$. It is clear that $I=F_1$ (since $F_1\subset I$ and $H_n=k1\oplus F_1$). Hence we have, for $m\geq 0$, $I^m= F_1^m \subset F_m$. Conversely we have $x_{ij}\in I$ and $z_{ij} \in I^2$, hence $F_m \subset I^m$. We obtain $I^m=F_m$ for any $m$. 
		
		A nonzero element $x$ in $H_n$ is a  linear combination of elements of $\mathcal B$, whose (finite) set of weights is bounded, hence $x\not \in F_m$ for $m$ large enough. This concludes the proof. 
	\end{proof}

\section{Application to orthogonal/symplectic Hopf algebras}\label{sec:appl}

We now apply Theorem \ref{thm:HnDS} to prove that the universal orthogonal or symplectic Hopf algebras are residually finite-dimensional. Recall that for a matrix $E\in \GL_n(k)$, $n\ge 1$, the Hopf algebra $\mathcal B(E)$ \cite{dvl} is the $k$-algebra presented by generators
 $(a_{ij})_{1 \leq i,j \leq n}$, submitted to the  relations:
 $$E^{-1} {a^t} E{a} =  I_n =  {a} E^{-1}{a^t} E.$$
 The Hopf algebra structure is given by 
 \[\Delta(a_{ij})=\sum_l a_{il}\otimes a_{lj}, \ \varepsilon(a_{ij})=\delta_{ij}, \ S(a) = E^{-1} {a^t} E\]
 and the Kac type case is when $E$ is symmetric or anti-symmetric, for example $E=I_n$ or $E=J_{2n}$, with $J_{2n}$ the symplectic matrix 
 \[J_{2n}=\begin{pmatrix}
          0 & I_n \\ -I_n & 0
         \end{pmatrix}\in \GL_{2n}(k).\]

 When $k=\mathbb C$, we have
 $\mathcal B(I_n) = \mathcal O(O_n^+)$, the coordinate algebra of Wang's  free orthogonal quantum group $O_n^+$ \cite{wan95}.
 It is known that, while $\mathcal O(O_2^+)$ is not distribution separated \cite{ffs}, the algebra $\mathcal O(O_n^+)$ is residually finite-dimensional for any $n\geq 2$ \cite[Theorem 2.4]{chi}.  We prove that this latter property holds over any field, and while we do not  know whether $B(I_n)$  is distribution separated for $n\geq 3$,  we prove that a closely related property holds.
 
 Let $ \pi : \mathcal B(E) \longrightarrow k\mathbb Z_2$ be the unique (Hopf) algebra map such that $\pi(a_{ij})=\delta_{ij}g$, where $g$ denotes the generator of the cyclic group $\mathbb Z_2$. We put $J =\mathrm{Ker}(\pi)$.

\begin{theorem}\label{thm:B}
If $E\in \mathrm{GL}_n(k)$ is symmetric or anti-symmetric, 
the ideal $J\subset \mathcal B(E)$ is residually nilpotent, and hence $\mathcal B(E)$ 
is residually finite-dimensional.
\end{theorem}

\begin{proof}
 Recall from \cite[Proposition 12]{bi24} that since $E^tE^{-1}=\pm I_n$ and $H(I_n)=H(-I_n)$, there is a Hopf   algebra isomorphism
 \begin{align*}
  H_n\rtimes k\mathbb Z_2 & \simeq \mathcal B(E) * k\Z_2 \\
  u, \ v, \ g & \mapsto ag , E^tga (E^t)^{-1}, g\\
  ug, g & \mapsfrom a, g 
 \end{align*}
 where the left hand side is a crossed product by the action associated to the order $2$ automorphism of $H_2$ defined by $\tau(u)= (E^t)^{-1}v E^t$ and $\tau(v)=E^tu(E^t)^{-1}$, and where the right hand side is the free product of algebras.
 The algebra map $\pi : \B(E)\to k\Z_2$ is then the composition of $\varepsilon \otimes {\rm id}$ with the above embedding $\theta : \mathcal B(E)   \hookrightarrow H_n \rtimes k\mathbb Z_2$, and $\theta(J) \subset I\otimes k\mathbb Z_2$, where as usual $I$ is the augmentation ideal of $H_n$. We then have, for any $r\ge 1$,  
 $\theta(J^r)\subset (I\otimes k\mathbb Z_2)^r\subset I^r\otimes k\mathbb Z_2$, and 
 \[\theta\left(\bigcap_{r\ge  1} J^r\right) = \bigcap_{r\ge 1} \theta(J)^r \subset \bigcap_{r\ge 1} (I^r\otimes k\mathbb Z_2) =\left(\bigcap_{r\ge 1} I^r\right) \otimes k \mathbb Z_2 
 \] 
 Hence since $\theta$ is injective Theorem  \ref{thm:HnDS} gives $\bigcap_{r\ge  1} J^r=\{0\}$, as claimed. The ideal $J$ has finite codimension, hence the ideals $J^r$ all have finite codimension in $\mathcal B(E)$ by \cite[Corollary 1.3]{roro}. We conclude that $\mathcal B(E)$ is residually finite-dimensional.
\end{proof}

\begin{rmq}
 The notion of residual finite-dimensionality in \cite{chi} is stronger than ours (the meaning there is that finite-dimensional $*$-representations on Hilbert spaces separate the elements), so we do not claim that, in the case of $\mathcal O(O_n^+)$, Theorem \ref{thm:B} recovers the exact meaning of \cite[Theorem 2.4]{chi}. 
\end{rmq}

\begin{rmq}
Assume that ${\rm char}(k)\not=2$, and denote by $\varepsilon_-$ the algebra map $\mathcal B(E)\to k$ defined by $\varepsilon_-(a_{ij})=-\delta_{ij}$.  The representation-theoretic meaning of the residual nilpotence of the ideal $J$ is that the finite-dimensional representations of $\mathcal B(E)$ (still with   $E$ symmetric or anti-symmetric) whose composition factors are $\varepsilon$ and $\varepsilon_-$ separate the elements of $\mathcal B= \mathcal B(E)$. Indeed each of the finite-dimensional algebras 
$\mathcal B/J^r$ contains the nilpotent ideal $J/J^r$, with $(\mathcal B/J^r)/(J/J^r)\simeq \mathcal B/J \simeq k\times k$, hence the composition factors of the finite-dimensional representations of $\mathcal B/J^r$ are $\varepsilon$ and $\varepsilon_-$.
\end{rmq}

In characteristic $2$, symmetric and anti-symmetric matrices coincide and 
Theorem \ref{thm:B} can be strengthened as follows.

\begin{theorem}
 If ${\rm char}(k)=2$ and $E$ is symmetric, then  the Hopf algebra $\mathcal B(E)$ is distribution separated for any $n\geq 2$.
\end{theorem}

\begin{proof}  If ${\rm char}(k)=2$, we have $k\mathbb Z_2 \simeq k[t]/(t^2)$, and $\pi$ corresponds to $\pi : \mathcal B(E) \to k[t]/(t^2)$ defined by $\pi(x) = \varepsilon(x) + d(x)t$, where $d : \mathcal B(E)\to k$ is the unique $\varepsilon$-derivation such that $d(a)=I_n$. We then have $J={\rm Ker}(\pi) = I \cap {\rm Ker}(d)$. Since $d$ is an $\varepsilon$-derivation, we have $I^2\subset \mathrm{Ker}(d)$ and hence $I^2\subset I \cap \mathrm{Ker}(d)=J$. We get that $I^{2r}\subset J^r$ for any $r\geq 1$, hence using Theorem \ref{thm:B}, we have $\cap_{r\geq 1}I^r \subset \cap_{r\ge 1}I^{2r}\subset \cap_{r\geq 1} J^r=\{0\}$, and we conclude that $\mathcal B(E)$ is indeed distribution separated.
\end{proof}

\end{document}